\documentclass[11pt,a4paper]{article}

\usepackage[hmargin=22mm,top=21mm,bottom=22mm,footskip=11mm]{geometry}
\usepackage{amsmath,amssymb,amsthm,mathtools}
\usepackage{enumitem}
\usepackage{hyperref}
\hypersetup{
    pdftitle={Matching Stability in Balanced Partite Hypergraphs},
    pdfauthor={Mengyu Cao, Mei Lu, and Haixiang Zhang},
    pdfsubject={The matching problem for non-trivial partite hypergraphs},
    pdfkeywords={matching, vertex cover, partite hypergraph, intersecting family},
    hidelinks
}
\usepackage{microtype}
\usepackage{authblk}
\usepackage{aliascnt}
\usepackage[noabbrev]{cleveref}
\allowdisplaybreaks

\newcommand{\E}{\mathbb E}
\newcommand{\cA}{\mathcal A}
\newcommand{\cB}{\mathcal B}
\newcommand{\cD}{\mathcal D}
\newcommand{\cE}{\mathcal E}
\newcommand{\cF}{\mathcal F}
\newcommand{\cG}{\mathcal G}
\newcommand{\cJ}{\mathcal J}
\newcommand{\cP}{\mathcal P}
\newcommand{\ind}{\mathbf 1}
\newcommand{\cR}{\mathcal R}
\newcommand{\cS}{\mathcal S}
\newcommand{\cT}{\mathcal T}
\newcommand{\cW}{\mathcal W}
\newcommand{\bx}{\mathbf{x}}
\newcommand{\by}{\mathbf{y}}
\newcommand{\bz}{\mathbf{z}}
\newcommand{\be}{\mathbf{e}}
\newcommand{\diff}{\setminus}
\DeclareMathOperator{\Var}{Var}

\newtheorem{theorem}{Theorem}[section]
\newaliascnt{proposition}{theorem}
\newtheorem{proposition}[proposition]{Proposition}
\aliascntresetthe{proposition}
\crefname{proposition}{Proposition}{Propositions}
\Crefname{proposition}{Proposition}{Propositions}

\newaliascnt{corollary}{theorem}
\newtheorem{corollary}[corollary]{Corollary}
\aliascntresetthe{corollary}
\crefname{corollary}{Corollary}{Corollaries}
\Crefname{corollary}{Corollary}{Corollaries}

\newaliascnt{lemma}{theorem}
\newtheorem{lemma}[lemma]{Lemma}
\aliascntresetthe{lemma}

\newaliascnt{conjecture}{theorem}
\newtheorem{conjecture}[conjecture]{Conjecture}
\aliascntresetthe{conjecture}

\crefname{theorem}{Theorem}{Theorems}
\Crefname{theorem}{Theorem}{Theorems}
\crefname{lemma}{Lemma}{Lemmas}
\Crefname{lemma}{Lemma}{Lemmas}
\crefname{conjecture}{Conjecture}{Conjectures}
\Crefname{conjecture}{Conjecture}{Conjectures}
\crefname{section}{Section}{Sections}
\Crefname{section}{Section}{Sections}
\crefname{subsection}{Section}{Sections}
\Crefname{subsection}{Section}{Sections}
\setlist[enumerate]{label=\textup{(\roman*)},leftmargin=8mm,itemsep=2pt,topsep=3pt}
\title{\vspace{-1.5em}Matching Stability in Balanced Partite Hypergraphs}
\author[1]{Mengyu Cao\thanks{E-mail: \texttt{myucao@ruc.edu.cn}.}}
\author[2]{Mei Lu\thanks{E-mail: \texttt{lumei@tsinghua.edu.cn}.}}
\author[2]{Haixiang Zhang\thanks{Corresponding author. E-mail: \texttt{zhang-hx22@mails.tsinghua.edu.cn}.}}
\affil[1]{\small Institute for Mathematical Sciences, Renmin University of China,
    Beijing 100086, China}
\affil[2]{\small Department of Mathematical Sciences, Tsinghua University,
    Beijing 100084, China}
\date{}

\begin{document}
    \maketitle
    \vspace{-2em}
    \setlength{\abovedisplayskip}{7pt plus 2pt minus 3pt}
    \setlength{\belowdisplayskip}{7pt plus 2pt minus 3pt}

    \begin{abstract}
        Let $\cF$ be a balanced $r$-partite $r$-uniform hypergraph
        with $n$ vertices in each part. Suppose that $\cF$ has no
        matching of size $s+1$ and no vertex cover of size $s$.
        We determine the maximum size of $\cF$ and all extremal families
        for every $r\ge3$ and $1\le s<n$ once $n$ exceeds an absolute
        constant. For $s\le n-2$ the maximum is
        $sn^{r-1}-(n-1)^{r-1}+n-s$, as conjectured by Lu and Ma for
        $r\ge4$. For $s=n-1$ it is larger by $n-2$. In this case every
        extremal family has two vertices in different parts that no
        matching covers together.
    \end{abstract}

    \section{The extremal problem and main results}
    \subsection{Matchings and vertex covers}

    A \emph{matching} in a hypergraph $\cF$ is a set of pairwise
    disjoint edges. A \emph{vertex cover} is a set of vertices meeting
    every edge. Write $\nu(\cF)$ for the maximum size of a matching
    and $\tau(\cF)$ for the minimum size of a vertex cover. Since a cover
    must meet the edges of a matching in distinct vertices,
    $\nu(\cF)\le\tau(\cF)$. On a fixed vertex set, how many $r$-element
    sets can a family $\cF$ contain if $\nu(\cF)\le s<\tau(\cF)$?

    First impose only the matching condition. Erd\H{o}s and
    Gallai~\cite{EG} determined the maximum number of edges in an
    $m$-vertex graph with matching number at most $s$. For $r\ge3$
    and $m\ge r(s+1)$, Erd\H{o}s~\cite{E} conjectured that the
    corresponding maximum for $r$-element subsets of an $m$-set is
    \[
        \max\left\{\binom{m}{r}-\binom{m-s}{r},\,
                    \binom{r(s+1)-1}{r}\right\}.
    \]
    The first construction takes all $r$-sets meeting a fixed $s$-set.
    The second takes all $r$-sets contained in a fixed set of $r(s+1)-1$
    vertices. The condition $\tau(\cF)>s$ excludes the first
    construction and every subfamily of it.

    For $s=1$, the matching condition means that any two edges meet.
    Such a family is called \emph{intersecting}. For $r\ge3$ and
    $m>2r$, the Erd\H{o}s--Ko--Rado theorem~\cite{EKR} gives the
    maximum $\binom{m-1}{r-1}$. If the edges have no common vertex,
    Hilton and Milner~\cite{HM} showed that the maximum drops to
    \[
        \binom{m-1}{r-1}-\binom{m-r-1}{r-1}+1.
    \]
    To attain this bound, fix an $r$-set and a vertex outside it.
    Keep the $r$-sets through that vertex that meet the fixed set,
    and add the fixed set itself. The same choice of a vertex and
    an exceptional edge underlies the partite construction below.

    \subsection{The partite problem and the Lu--Ma conjecture}

    Let $r\ge3$ and $1\le s<n$ be integers. Write $[n]=\{1,\ldots,n\}$.
    A \emph{balanced $r$-partite $r$-uniform hypergraph} has $r$ disjoint
    parts of size $n$, and each edge contains one vertex from each part.
    We take $X_i=\{i\}\times[n]$ for $i\in[r]$ and identify edges with
    vectors by writing
    \[
        \bx=(x_1,\ldots,x_r)\in\Omega=[n]^r
        \quad\longleftrightarrow\quad
        \{(1,x_1),\ldots,(r,x_r)\}.
    \]
    Thus $\bx$ and $\by$ intersect if and only if $x_i=y_i$ for some
    $i\in[r]$. We use bold letters for vectors, identifying each
    vector with its set of vertices even when it uses only some parts.
    When the part is clear, $x_i$ also denotes the vertex $(i,x_i)$.

    A matching \emph{covers} a vertex if one of its edges contains
    that vertex. It is \emph{perfect} if it covers all vertices.
    For a vertex set $U$ put
    $\cF-U=\{\be\in\cF:\be\cap U=\varnothing\}$. Unless we explicitly
    remove vertices from the parts, $\cF-U$ is a subfamily of the
    original product, with all densities computed in that product.
    The \emph{degree} $d_{\cF}(v)$ of a vertex $v$ is the number of
    edges of $\cF$ containing $v$. Its \emph{link} consists of the
    sets $\be\diff\{v\}$ for $\be\in\cF$ containing $v$.

    The \emph{full star} with \emph{center} $v$ consists of all
    $n^{r-1}$ edges of $\Omega$ through $v$. Choose a perfect
    matching $M$ of $\Omega$ uniformly at random. Each edge belongs
    to $M$ with probability $n/|\Omega|=1/n^{r-1}$. Hence
    \begin{equation}\label{eq:basic}
        \frac{|\cF|}{n^{r-1}}=\E|M\cap\cF|\le\nu(\cF).
    \end{equation}
    Thus the maximum under $\nu(\cF)\le s$ is $sn^{r-1}$, attained by
    $s$ full stars with centers in one part. Aharoni and
    Howard~\cite{AH} obtained this bound by partitioning $[n]^r$ into
    perfect matchings. For parts of sizes $n_1\le\cdots\le n_r$ and
    $s<n_1$, Frankl~\cite{F} proved the sharp bound
    $s\prod_{i=2}^r n_i$, attained by choosing the centers in a
    smallest part.

    The $s$ centers form a cover. Following Frankl and Nie~\cite{FN},
    we ask how many edges must be lost if there is no such cover.
    Define
    \[
        m_0(s,n;r)=
        \max\{|\cF|:\cF\subseteq[n]^r,\ \nu(\cF)\le s<\tau(\cF)\}.
    \]
    We call a family attaining this maximum an \emph{extremal family}.
    For $r=2$, K\H{o}nig's theorem gives $\nu(\cF)=\tau(\cF)$.

    For $s=1$ the problem asks for a largest \emph{non-trivial
    intersecting family}, that is, an intersecting family with no
    common vertex. Borg~\cite[Theorem~2.3]{Borg} determined the
    maximum and all equality cases for $n\ge3$. In particular,
    \[
        m_0(1,n;r)=n^{r-1}-(n-1)^{r-1}+n-1.
    \]
    To see why the last term is $n-1$, take a star centered in
    $X_1$ and fix an edge outside it. Keep the edges of the star
    meeting this edge. They all meet it outside $X_1$, so we may add
    all $n-1$ edges that agree with it outside $X_1$ and avoid the center.

    Lu and Ma~\cite{LM} added full stars at $s-1$ other vertices
    of $X_1$. Each contributes $n^{r-1}-1$ new
    edges, giving $sn^{r-1}-(n-1)^{r-1}+n-s$ in total.
    For $r=3$ this is $(s-1)n^2+3n-s-1$. Theorem~1.3 of their
    preprint states that for $n>\max\{s,162\}$ a family with
    $\nu(\cF)=s$ and at least $(s-1)n^2+3n-s$ edges has a cover of
    size $s$. We return to the case $s=n-1$ in \cref{sec:examples}.

    For $r\ge4$, Lu and Ma~\cite[Conjecture~1.4]{LM} asked whether
    exceeding the size of their construction likewise forces a cover
    of size $s$ when $\nu(\cF)=s$. By \eqref{eq:basic}, a family
    exceeding this size has matching number at least $s$. Thus, with
    the construction in \cref{sec:examples}, the question takes the
    following form when the threshold for $n$ is uniform in $s$
    (see also Frankl and Nie~\cite[Conjecture~1.3]{FN}).

    \begin{conjecture}\label{conj:LM}
        For every $r\ge4$ there exists $n_0(r)$ such that for all
        $n\ge n_0(r)$ and $1\le s<n$,
        \[
            m_0(s,n;r)=sn^{r-1}-(n-1)^{r-1}+n-s.
        \]
    \end{conjecture}

    Frankl and Nie~\cite[Theorems~1.6 and~1.7]{FN} proved this formula
    for $s=1$, $r\ge3$ and $n\ge2$, and for fixed $r\ge3$ and $s\ge2$
    when $n$ is sufficiently large in terms of $r$ and $s$.
    The latter result does not cover $s=n-1$ as $n$ grows.
    At this endpoint a matching of size $s+1$ must cover every
    vertex, so it suffices to prevent two vertices from being covered
    together. This gives a larger family. Our bound on $n$ is
    independent of both $r$ and $s$.

    \begin{theorem}\label{thm:main}
        There is an absolute constant $n_0\ge3$ such that for all
        $n\ge n_0$, $r\ge3$ and $1\le s<n$,
        \[
            m_0(s,n;r)=sn^{r-1}-(n-1)^{r-1}+
            \begin{cases}
                n-s,&1\le s\le n-2,\\
                n-1,&s=n-1.
            \end{cases}
        \]
    \end{theorem}

    \subsection{The extremal families}\label{sec:examples}

    We give the constructions for $n\ge3$. Deleting one vertex from
    each part leaves $(n-1)^{r-1}$ edges in any full star whose
    center survives.

    Choose $T\subseteq X_1$ with $|T|=s-1$, a vertex $u\in X_1\diff T$
    and $\bz=(z_2,\ldots,z_r)\in[n]^{r-1}$. The construction of
    Lu and Ma~\cite{LM} is
    \[
        \cE_s=\{\be\in\Omega:\be\cap T\ne\varnothing\}
        \cup\{\be\in\Omega:u\in\be,\ \be\cap\bz\ne\varnothing\}
        \cup\{\be\in\Omega:\bz\subseteq\be\}.
    \]
    Among the edges avoiding $T$, those through $u$ meet $\bz$ and
    the others contain $\bz$. Hence they meet pairwise. They have no
    common vertex. Indeed, they use at least two vertices of $X_1$,
    and an edge through $u$ can meet $\bz$ while avoiding any one
    prescribed vertex of $\bz$.
    A cover of size at most $s$ must contain $T$, as any omitted vertex
    of $T$ extends to an edge avoiding the cover. Thus $\tau(\cE_s)>s$.
    A matching uses at most one edge avoiding $T$, and any such edge
    extends to a matching of size $s$ using the full stars at $T$.
    Counting first by the vertex in $X_1$ gives
    \[
        |\cE_s|=(s-1)n^{r-1}+\big(n^{r-1}-(n-1)^{r-1}\big)+(n-s)
               =sn^{r-1}-(n-1)^{r-1}+n-s.
    \]

    For $s=n-1$, a perfect matching must cover any two prescribed
    vertices $a\in X_1$ and $b\in X_2$. We prevent this as follows.
    Two families $\cA,\cB\subseteq[n]^d$ on the same $d$ parts are
    \emph{cross-intersecting} if $\bx\cap\by\ne\varnothing$ for all
    $\bx\in\cA$ and $\by\in\cB$. Take nonempty cross-intersecting
    families $\cA,\cB$ on the last $r-2$ parts and let $\cD(\cA,\cB)$
    consist of
    \begin{enumerate}
        \item all edges avoiding both $a$ and $b$,
        \item all edges through $a$ avoiding $b$ whose last $r-2$
        coordinates form a vector in $\cA$, and
        \item all edges through $b$ avoiding $a$ whose last $r-2$
        coordinates form a vector in $\cB$.
    \end{enumerate}
    No edge contains both $a$ and $b$, and two edges covering them
    separately must intersect. The first class contains a matching of
    size $n-1$. Its only covers of size at most $n-1$ are
    $X_1\diff\{a\}$ and $X_2\diff\{b\}$, since a cover must contain a
    whole remaining part. Each of these sets misses an edge of another
    class. Thus $\nu(\cD(\cA,\cB))=n-1$ and $\tau(\cD(\cA,\cB))=n$.
    The three classes are disjoint, so
    \begin{equation}\label{eq:D}
        |\cD(\cA,\cB)|=(n-1)^2n^{r-2}+(n-1)(|\cA|+|\cB|).
    \end{equation}

    Fix $\bz=(z_3,\ldots,z_r)\in[n]^{r-2}$. Take $\cA=\{\bz\}$
    and $\cB=\{\bx\in[n]^{r-2}:\bx\cap\bz\ne\varnothing\}$.
    Denote the resulting family by $\cD_1$. By \eqref{eq:D},
    \[
        |\cD_1|=(n-1)^2n^{r-2}+(n-1)\big(1+n^{r-2}-(n-1)^{r-2}\big)
               =(n-1)n^{r-1}-(n-1)^{r-1}+n-1.
    \]
    Thus $|\cD_1|=|\cE_{n-1}|+n-2$, disproving \cref{conj:LM} at
    $s=n-1$. For $r=3$ the same example has $(n-2)n^2+3n-2$ edges.
    For $n>162$ it also contradicts the endpoint $s=n-1$ of
    Theorem~1.3 in the preprint of Lu and Ma~\cite{LM}, where the
    stated threshold for a cover of size $n-1$ is $(n-2)n^2+2n+1$.

    When $r=4$ there are two further examples. For three vertices $Q$
    in distinct parts let
    $\cT(Q)=\{\be\in\Omega:|\be\cap Q|\ge2\}$.
    This family is intersecting with no common vertex, and
    $|\cT(Q)|=n+3n(n-1)=|\cE_1|$. Taking $\cA=\cB$ to be the same
    full star in $[n]^2$ gives a family $\cD_2$ with
    $|\cD_2|=|\cD_1|$ by \eqref{eq:D}.

    \begin{corollary}\label{cor:eq}
        Under the hypotheses of \cref{thm:main}, the following are all
        extremal families up to permuting the parts and relabeling
        vertices within each part.
        \begin{enumerate}
            \item If $s\le n-2$, the family is $\cE_s$, with the additional
            possibility $\cT(Q)$ when $(r,s)=(4,1)$.
            \item If $s=n-1$, the family is $\cD_1$, with the additional
            possibility $\cD_2$ when $r=4$.
        \end{enumerate}
    \end{corollary}

    The two families in each exceptional case have different minimum
    degrees $\min_v d_{\cF}(v)$. For $r=4$ these are $1$ and $n$ for
    $\cE_1$ and $\cT(Q)$, and $n-1$ and $n(n-1)$ for $\cD_1$ and
    $\cD_2$, respectively.

    In \cref{sec:reduction} we reduce both results to \cref{prop:structure}.
    We prove the approximation needed there in \cref{sec:approx}
    using the switching and matching arguments of
    \cref{sec:stars,sec:extension}.

    \section{Structure of near-extremal families}\label{sec:reduction}

    In $\cE_s$ a matching uses at most one edge outside the $s-1$ full
    stars. In $\cD_1$ a matching misses at least one of two fixed
    vertices. The following proposition shows why these two examples
    suffice.

    \begin{proposition}\label{prop:structure}
        For all sufficiently large $n$, let $r\ge3$, $1\le s<n$ and
        $\cF\subseteq[n]^r$ satisfy
        \[
            \nu(\cF)\le s<\tau(\cF),\qquad |\cF|>sn^{r-1}-(n-1)^{r-1}.
        \]
        Then at least one of the following holds.
        \begin{enumerate}
            \item There is a set $T$ of $s-1$ vertices such that
            $\cF-T$ is intersecting.
            \item We have $s=n-1$, and there are two vertices in different
            parts that no matching in $\cF$ covers together.
        \end{enumerate}
    \end{proposition}

    \subsection{Bounds from intersecting families}

    We use the following results of Borg~\cite[Theorems~2.2 and~2.3]{Borg}
    for signed sets, specialized to vectors in $[n]^d$.
    In the statements below $\cE_1$ and $\cT(Q)$ are formed on $d$ parts.

    \begin{theorem}\label{thm:Borg}
        Let $n\ge3$ and $d\ge1$.
        \begin{enumerate}
            \item If $\cA,\cB\subseteq[n]^d$ are nonempty and
            cross-intersecting, then
            \[
                |\cA|+|\cB|\le n^d-(n-1)^d+1.
            \]
            Equality holds precisely when, after possibly exchanging
            $\cA$ and $\cB$, we have $\cA=\{\bz\}$ and
            $\cB=\{\bx\in[n]^d:\bx\cap\bz\ne\varnothing\}$ for some
            $\bz\in[n]^d$, or when $d=2$ and $\cA=\cB$ is a full star.
            \item If $d\ge3$ and $\cG\subseteq[n]^d$ is intersecting with
            no common vertex, then
            \[
                |\cG|\le n^{d-1}-(n-1)^{d-1}+n-1.
            \]
            Up to relabeling, equality holds precisely for $\cE_1$ and,
            when $d=4$, also for $\cT(Q)$.
        \end{enumerate}
    \end{theorem}

    For $d=3$ the family of edges containing at least two of three
    fixed vertices in distinct parts is already of the form $\cE_1$.
    The isomorphisms in Borg's statement of \textup{(ii)} preserve
    the parts up to a permutation. Indeed, in each model family
    there is an edge for which every replacement of a single vertex
    within its part gives another edge. Take $\{u\}\cup\bz$ in
    $\cE_1$ or an edge containing $Q$ in $\cT(Q)$. The image of the
    original edge uses every part once. Each replacement must therefore
    map to the same part as the vertex it replaces.

    \begin{proof}[Proof of \cref{thm:main,cor:eq} assuming \cref{prop:structure}]
        Let $\cF$ be extremal. The constructions in \cref{sec:examples}
        give $|\cF|>sn^{r-1}-(n-1)^{r-1}$, so \cref{prop:structure} applies.

        \smallskip
        \noindent\textit{Case \textup{(i)}.}
        Let $|T|=s-1$ and suppose that $\cG=\cF-T$ is intersecting.
        It has no common vertex since $\tau(\cF)>s$. If $T$ meets two
        parts, two of the stars at $T$ share $n^{r-2}$ edges. By
        \cref{thm:Borg}\textup{(ii)},
        \[
            |\cF|\le sn^{r-1}-(n-1)^{r-1}+n-1-n^{r-2}
                  <sn^{r-1}-(n-1)^{r-1}+n-s,
        \]
        since $n^{r-2}\ge n>s-1$.

        We may therefore take $T\subseteq X_1$. For $v\in X_1\diff T$
        let $\cA_v$ be the link of $v$ in $\cG$. At least two links
        are nonempty, and any two with distinct centers are
        cross-intersecting. If the links are pairwise disjoint as
        subsets of $[n]^{r-1}$, apply \cref{thm:Borg}\textup{(i)} to one
        nonempty link and the union of the others. This gives
        $|\cG|\le n^{r-1}-(n-1)^{r-1}+1$.

        Otherwise some $\bz$ belongs to the links of two distinct vertices.
        Every member of every link meets $\bz$, since we can compare it
        with a copy of $\bz$ in a different link. Thus
        $\cG^+=\cG\cup\{\{v\}\cup\bz:v\in T\}$ is intersecting with no
        common vertex. By \cref{thm:Borg}\textup{(ii)},
        $|\cG|+s-1=|\cG^+|\le n^{r-1}-(n-1)^{r-1}+n-1$. In either case
        \[
            |\cF|\le(s-1)n^{r-1}+|\cG|\le sn^{r-1}-(n-1)^{r-1}+n-s.
        \]

        This excludes $s=n-1$, since then $\cD_1$ has $n-2$ more edges.
        For $s=1$ the result follows from
        \cref{thm:Borg}\textup{(ii)}. Let $2\le s\le n-2$.
        Equality in the bound just proved requires
        $T\subseteq X_1$ after relabeling, all stars at $T$ to be full,
        and $|\cG|=n^{r-1}-(n-1)^{r-1}+n-s$ for $\cG=\cF-T$. Since $n-s\ge2$, the
        links cannot be pairwise disjoint, as this would give
        $|\cG|\le n^{r-1}-(n-1)^{r-1}+1$.
        Thus the family $\cG^+$ above attains equality
        in \cref{thm:Borg}\textup{(ii)}.

        Each vertex of $T$ has degree one in $\cG^+$. This excludes
        $\cT(Q)$ for $r=4$, since its minimum degree is $n$.
        If $r\ge4$ and $\cG^+$ is of the form $\cE_1$ with center
        outside $X_1$, fix a vertex of $T$, the center and one of
        the fixed vertices outside $X_1$ in its defining vector. These three
        vertices lie in $n^{r-3}>1$ edges of $\cG^+$, again impossible.
        For $r=3$ the three prescribed vertices of $\cE_1$ play
        symmetric roles. Thus in every case $\cG^+$ is of the form
        $\cE_1$ with a center $u\in X_1$. Its degree is $n^{r-1}-(n-1)^{r-1}>1$,
        so $u\notin T$. Replacing the edges of $\cG^+$ meeting $T$
        by the full stars at $T$ gives $\cF=\cE_s$.

        \smallskip
        \noindent\textit{Case \textup{(ii)}.}
        Suppose $s=n-1$ and no matching in $\cF$ covers both $a\in X_1$
        and $b\in X_2$. Both vertices have positive degree, since
        otherwise the other $n-1$ vertices of the same part form a cover.
        No edge contains both. Project the edges through $a$ and through
        $b$ onto the last $r-2$ parts to obtain $\cA$ and $\cB$,
        respectively. Two disjoint projections would give two disjoint
        edges covering $a$ and $b$. Hence $\cA,\cB$ are cross-intersecting
        and $\cF\subseteq\cD(\cA,\cB)$. By \eqref{eq:D} and
        \cref{thm:Borg}\textup{(i)},
        \[
            |\cF|\le(n-1)^2n^{r-2}+(n-1)\big(n^{r-2}-(n-1)^{r-2}+1\big)
                   =(n-1)n^{r-1}-(n-1)^{r-1}+n-1.
        \]

        Equality requires $\cF=\cD(\cA,\cB)$
        and $|\cA|+|\cB|=n^{r-2}-(n-1)^{r-2}+1$.
        By \cref{thm:Borg}\textup{(i)} this gives $\cD_1$ and,
        for $r=4$, also $\cD_2$.
    \end{proof}

    \subsection{Stars forced by uncovered edges}

    We now consider sequences with $n\to\infty$, allowing $r$ and $s$
    to vary with $n$. We use $a=O(b)$ to mean that $|a|\le Cb$
    eventually for a constant $C$ independent of the index of the
    sequence, and $a=o(b)$ to mean that $|a|\le\eta b$ eventually
    for every fixed $\eta>0$. For nonnegative quantities, $a=\Theta(b)$
    means that $a=O(b)$ and $b=O(a)$. The same conventions apply
    with $m\to\infty$.

    Under the hypotheses of \cref{prop:structure}, the deficit in the matching bound
    \eqref{eq:basic} satisfies
    \[
        0\le\Delta:=s-\frac{|\cF|}{n^{r-1}}<(1-1/n)^{r-1}.
    \]
    The next lemma, proved in \cref{sec:approx}, specifies how few
    edges a set of $s$ vertices must miss for our argument to work.

    \begin{lemma}\label{lem:approx}
        Suppose $n\to\infty$, $\nu(\cF)\le s<\tau(\cF)$ and
        $|\cF|>sn^{r-1}-(n-1)^{r-1}$. Suppose also that whenever $s=n-1$, any two
        vertices in different parts are covered together by some
        matching in $\cF$. After passing to a subsequence, one of
        the following holds.
        \begin{enumerate}
            \item $(1-1/n)^{r-1}\to1$ and deleting some $s-1$ vertices leaves
            an intersecting family.
            \item $(1-1/n)^{r-1}\to\lambda<1$ and there is a set $S$ of $s$ vertices
            with $|\cF-S|=o(n^{r-1})$ and $|\cF-S|=O((n-1)^{r-1})$.
        \end{enumerate}
    \end{lemma}

    Suppose now that \cref{prop:structure} fails along a sequence
    with $n\to\infty$. By \cref{lem:approx} we may assume that
    \textup{(ii)} of that lemma holds. The two estimates for $S$ serve
    different purposes. If $\lambda>0$, the first gives
    $|\cF-S|=o((n-1)^{r-1})$. If $\lambda=0$, a quantity of order
    $o(n^{r-1})$ may still be much larger than $(n-1)^{r-1}$,
    so we need the second estimate.

    Call an edge of $\cF-S$ \emph{uncovered}. There is at least one
    since $\tau(\cF)>s$. To extend such an edge $\by$ to a matching of
    size $s+1$, it suffices to find $s$ disjoint edges of $\cF$ avoiding
    $\by$, one through each vertex of $S$. We must avoid two kinds of
    edges in this search. Put
    \[
        \cW=\{\be\in\Omega:\be\cap S\ne\varnothing,\ \be\notin\cF\}
              \ \cup\ \{\be\in\Omega:|\be\cap S|\ge2\}.
    \]
    Counting incidences with $S$ and subtracting one
    for each edge of $\cF$ meeting $S$ leaves at least one count for
    every edge of $\cW$. Thus
    \begin{equation}\label{eq:budget}
        |\cW|\le sn^{r-1}-|\cF|+|\cF-S|<(n-1)^{r-1}+|\cF-S|.
    \end{equation}

    For any edge $\by$, let $\Omega_{\by}$ be the product left after
    deleting the vertices of $\by$, and put $\cW_{\by}=\cW\cap\Omega_{\by}$.
    If $\by$ is uncovered, every perfect matching of $\Omega_{\by}$ meets
    $\cW_{\by}$. Otherwise its edges through $S$ would be $s$ distinct
    members of $\cF$, all disjoint from $\by$. Each surviving edge
    belongs to a uniform perfect matching of $\Omega_{\by}$ with
    probability $1/(n-1)^{r-1}$. Taking expectations gives
    \begin{equation}\label{eq:block}
        (n-1)^{r-1}\le|\cW_{\by}|\le|\cW|<(n-1)^{r-1}+|\cF-S|
        \qquad(\by\in\cF-S).
    \end{equation}

    Thus the same family $\cW$, of size $O((n-1)^{r-1})$, must meet every
    perfect matching after \emph{each} uncovered edge is deleted.
    We use the following fact twice, first to compare different
    deletions and then to obtain a full star.

    \begin{lemma}\label{lem:blocker}
        Let $m\to\infty$ and let $\cR\subseteq[m]^r$ meet every
        perfect matching.
        \begin{enumerate}
            \item If $|\cR|=O(m^{r-1})$, some full star $\cS$ satisfies
            $|\cS\diff\cR|=o(m^{r-1})$.
            \item If $|\cR|=(1+o(1))m^{r-1}$, some full star $\cS$ satisfies
            $|\cS\diff\cR|=O(|\cR|-m^{r-1})$.
        \end{enumerate}
    \end{lemma}

    We prove \cref{lem:blocker}\textup{(ii)} by switching pairs of
    edges in \cref{sec:stars}. Part \textup{(i)} follows from the
    matching result in \cref{sec:extension}.

    \begin{proof}[Proof of \cref{prop:structure} assuming \cref{lem:approx,lem:blocker}]
        For the counterexamples above, we first bound $|\cF-S|$
        by comparing the stars forced by different uncovered edges.
        For each uncovered $\by$, choose a full star $\cS_{\by}$ in
        $\Omega_{\by}$ maximizing $|\cS_{\by}\cap\cW_{\by}|$. By
        \eqref{eq:block}, $|\cW_{\by}|=O((n-1)^{r-1})$. Applying
        \cref{lem:blocker}\textup{(i)} to a choice of $\by$ minimizing
        this maximum gives
        \[
            \min_{\by\in\cF-S}|\cS_{\by}\cap\cW_{\by}|
                =(1-o(1))(n-1)^{r-1}.
        \]
        We compare these stars as subsets of $\Omega$.

        Suppose two uncovered edges $\by,\by'$ differ in at least $r/2$ coordinates. Stars
        with distinct centers share at most $(n-1)^{r-2}$ edges. For the
        same center, each differing coordinate outside its part allows
        only $n-2$ choices in the intersection. Thus
        \[
            \frac{|\cS_{\by}\cap\cS_{\by'}|}{(n-1)^{r-1}}
            \le \max\left\{\frac1{n-1},
               \left(1-\frac1{n-1}\right)^{r/2-1}\right\}
            \le\sqrt{\lambda}+o(1).
        \]
        Indeed the second term is at most
        $(1-1/n)^{r/2-1}\to\sqrt{\lambda}$.
        If $\lambda>0$, then $|\cF-S|=o((n-1)^{r-1})$, so
        $|\cW|\le(1+o(1))(n-1)^{r-1}$.
        Two such stars would contribute at least
        $(2-\sqrt{\lambda}-o(1))(n-1)^{r-1}$ edges to $\cW$, a contradiction.
        If $\lambda=0$, the intersection is $o((n-1)^{r-1})$. For any fixed $q$,
        $q$ uncovered edges pairwise differing in at least $r/2$ coordinates
        would then contribute at least $(q-o(1))(n-1)^{r-1}$ edges to $\cW$ by
        inclusion--exclusion. Choosing an integer
        $q>\limsup_{n\to\infty}|\cW|/(n-1)^{r-1}$ gives a contradiction.

        Take a maximal collection of uncovered edges pairwise differing in
        at least $r/2$ coordinates. It has size $O(1)$, and every uncovered
        edge differs from a member in at most $r/2$ coordinates. Choosing
        the coordinates and their new entries gives
        \begin{equation}\label{eq:tiny}
            |\cF-S|=O\left(\sum_{i\le r/2}\binom ri(n-1)^i\right)
              =O(2^r n^{r/2})=o((n-2)^{r-2}).
        \end{equation}
        Indeed, $\lambda<1$ implies $\liminf r/n>0$, so
        $(n-2)^2(2\sqrt n/(n-2))^r\to0$.

        \emph{A missing star.}
        The set $S$ lies in one part. Otherwise all $n^{r-2}$ edges through
        two of its vertices in different parts belong to $\cW$. For any
        uncovered $\by$, exactly $(n-1)^{r-2}$ of these survive, so
        \[
            |\cW\diff\cW_{\by}|\ge (1-\lambda-o(1))n^{r-2},
        \]
        contrary to \eqref{eq:block}, since $|\cF-S|=o(n^{r-2})$.
        Take $S\subseteq X_1$.
        Now $\cW$ consists precisely of the missing edges meeting $S$.

        Fix one uncovered edge $\by$. By \eqref{eq:block},
        $0\le|\cW_{\by}|-(n-1)^{r-1}<|\cF-S|=o((n-1)^{r-1})$.
        Thus \cref{lem:blocker}\textup{(ii)} gives a star $\cS$
        in $\Omega_{\by}$ with center $v\in X_j$ and
        $|\cS\diff\cW_{\by}|=O(|\cF-S|)$. Since $|\cS|=(n-1)^{r-1}$,
        we also have $|\cW_{\by}\diff\cS|=O(|\cF-S|)=o((n-2)^{r-1})$
        by \eqref{eq:tiny}.

        If $\be\in\cS\diff\cW_{\by}$, deleting $\be$ from $\Omega_{\by}$
        removes all of $\cS$. Each remaining edge lies in a uniform
        perfect matching with probability $1/(n-2)^{r-1}$. Thus the
        expected number of edges from $\cW_{\by}$ in this matching
        is $o(1)$. Some such matching avoids $\cW_{\by}$. Adding $\be$
        gives a perfect matching of $\Omega_{\by}$ avoiding $\cW_{\by}$,
        a contradiction. Hence $\cS\subseteq\cW_{\by}$.

        \emph{The common coordinates of the uncovered edges.}
        For every uncovered $\by'$, \eqref{eq:block} gives
        $|\cS\diff\cW_{\by'}|<|\cF-S|=o((n-1)^{r-2})$. Hence $\by'$ avoids $v$.
        If $y_i'\ne y_i$ for some $i\ne j$, then the $(n-1)^{r-2}$ edges
        of $\cS$ using $y_i'$ are all lost on deleting $\by'$, a contradiction.
        Consequently the uncovered edges agree outside $X_j$. In particular,
        every edge through $v$ disjoint from any uncovered edge belongs to
        $\cS$ and is missing.

        If $j=1$, then $v\in S$, since every edge of $\cS$ meets $S$.
        Deleting $S\diff\{v\}$ leaves an intersecting family. Its edges
        through $v$ meet all uncovered edges, which also meet one another.
        If $j\ne1$, every vertex of $X_1$ except the one used by $\by$
        appears in $\cS$, so all $n-1$ of them belong to $S$. The edges of
        $\cF$ through the remaining vertex are precisely the uncovered
        edges. None contains $v$, and all meet every edge of $\cF$ through
        $v$. No matching covers the two vertices together.
        Both cases contradict the choice of the sequence.
    \end{proof}

    \section{Approximation by unions of stars}\label{sec:stars}

    The union of $s$ full stars centered in one part meets every
    perfect matching in exactly $s$ edges. For our family $\cF$ the
    count is at most $s$ and its mean is $s-\Delta$. How close must
    $\cF$ be to a union of stars?

    \subsection{The coordinate decomposition and unions of stars}

    If all centers lie in $X_i$, membership of an edge is decided by
    $x_i$ alone. We first measure how well a sum of functions of
    individual coordinates approximates the indicator of a family.

    Let $\cP=Y_1\times\cdots\times Y_r$, allowing unequal part sizes
    for use in \cref{sec:extension}. Let $\bx=(x_1,\ldots,x_r)$ be
    uniform on $\cP$. We write $\E f$ for $\E[f(\bx)]$ and
    $\Var f=\E f^2-(\E f)^2$. Two functions $f,g$ are orthogonal
    if $\E[fg]=0$. For $f\colon\cP\to\mathbb R$ and $i\in[r]$,
    define the average over the $i$-th coordinate by
    \[
        (A_i f)(x_1,\ldots,x_r)
        =\frac{1}{|Y_i|}\sum_{v\in Y_i}
          f(x_1,\ldots,x_{i-1},v,x_{i+1},\ldots,x_r).
    \]
    All other coordinates are held fixed. Averaging twice gives
    $A_i^2=A_i$. Also $A_i A_j=A_j A_i$ since the two sums can be
    taken in either order.

    Write $\mathrm{Id}$ for the identity operator.
    Expanding $\prod_{i=1}^r(A_i+(\mathrm{Id}-A_i))$ gives
    \[
        f=\sum_{I\subseteq[r]}f_I,\qquad
        f_I=\left(\prod_{i\in I}(\mathrm{Id}-A_i)\right)
             \left(\prod_{i\notin I}A_i\right)f.
    \]
    An empty product denotes $\mathrm{Id}$. For $i\notin I$ we have
    $A_i f_I=f_I$, so $f_I$ depends only on the coordinates in $I$.
    For $i\in I$ we have $A_i f_I=0$, so its mean in each of these
    coordinates is zero. Thus $\E[f_I f_J]=0$ for $I\ne J$, by
    averaging in a coordinate belonging to just one of $I,J$. Put
    \[
        V(f)=\sum_{|I|=1}\E f_I^2,\qquad
        \varepsilon(f)=\sum_{|I|\ge2}\E f_I^2.
    \]
    The first sum is the variance explained by individual coordinates.
    The second is the least mean squared error of an additive approximation,
    \[
        \varepsilon(f)=\min_{g_i\colon Y_i\to\mathbb R}
           \E\left(f(\bx)-\sum_{i=1}^r g_i(x_i)\right)^2.
    \]
    Indeed, $f_\varnothing+\sum_i f_{\{i\}}$ is such a sum, and the
    remaining terms are orthogonal to every function of one coordinate.

    For $\cG\subseteq\cP$ let $f=\ind_{\cG}$ be $1$ on $\cG$ and
    $0$ elsewhere, and write $V(\cG)$ and $\varepsilon(\cG)$ for the
    two sums. Then $f_\varnothing$ equals the density
    $\alpha=|\cG|/|\cP|$. Keeping $x_i=v$ fixed
    and averaging over \emph{all other} coordinates gives the density
    of the link of $v$,
    \[
        p_{\cG}(v)=\frac{|Y_i|\,d_{\cG}(v)}{|\cP|}
        =\left[\left(\prod_{j\ne i}A_j\right)f\right](\bx)
        =\alpha+f_{\{i\}}(\bx)\qquad(x_i=v\in Y_i).
    \]
    Hence by orthogonality,
    \begin{equation}\label{eq:projection}
        \sum_i\frac{1}{|Y_i|}\sum_{v\in Y_i}(p_{\cG}(v)-\alpha)^2
           =V(\cG)=\alpha(1-\alpha)-\varepsilon(\cG).
    \end{equation}
    Replacing $f$ by $1-f$ negates every nonconstant term, so taking
    complements leaves $\varepsilon(\cG)$ unchanged.

    Suppose now that $\cG\subseteq[n]^r$ is the union of $s$ full
    stars with centers $S\subseteq X_1$. Then $f(\bx)=\ind_{\{x_1\in S\}}$
    and $\alpha=s/n$. The only nonconstant term is $f_{\{1\}}=f-s/n$, so
    \[
        V(\cG)=\frac{s}{n}\left(1-\frac{s}{n}\right),
        \qquad \varepsilon(\cG)=0.
    \]
    Conversely, if $\varepsilon(\cG)=0$, then $f$ is a sum of functions of
    individual coordinates. At most one summand can be nonconstant,
    since varying two nonconstant summands independently would give
    at least three values. Thus $\cG$ is a union of stars centered in
    one part, possibly empty.

    What changes if the $s$ centers lie in several parts? For the
    union $\cG$ of the stars at $S$, the link density $p_{\cG}(x_i)$
    equals $1$ when $x_i\in S$ and otherwise equals the probability
    of meeting $S\diff X_i$. By independence its variance is
    \[
        \E f_{\{i\}}^2
        =\Pr(x_i\in S)\Pr(x_i\notin S)
          \Pr\big(\bx\cap(S\diff X_i)=\varnothing\big)^2
        =(1-\alpha)\Pr(\bx\cap S=\{x_i\}).
    \]
    Summing over $i$ and using \eqref{eq:projection} gives
    \[
        V(\cG)=(1-\alpha)\Pr(|\bx\cap S|=1),\qquad
        \varepsilon(\cG)=(1-\alpha)\Pr(|\bx\cap S|\ge2).
    \]
    Thus $\varepsilon(\cG)$ also detects overlaps between stars.

    For any $\cG\subseteq[n]^r$ and any union $\cS$ of full stars
    centered in one part, $\ind_{\cS}$ is a function of one coordinate.
    Writing $\triangle$ for symmetric difference, we obtain
    \[
        \frac{|\cG\triangle\cS|}{n^r}
          =\E(\ind_{\cG}-\ind_{\cS})^2\ge\varepsilon(\cG).
    \]
    Conversely, \cref{lem:middle} gives such a union with error at
    most $9\varepsilon(\cG)/(\alpha(1-\alpha))$ for $0<\alpha<1$.
    For $\alpha=o(1)$, \cref{lem:round} gives error
    $O(\varepsilon(\cG))$ if we allow centers in different parts.
    For $1-\alpha=o(1)$ we approximate the complement of $\cG$
    by a union of stars instead.

    \subsection{Bounding the error by switching pairs of edges}

    Exchanging vertices between two edges preserves the sum of any
    single-coordinate function over the pair. We show that the terms
    involving two or more coordinates allow an average gain of at
    least $n\varepsilon(\cF)/6$ edges in a random perfect matching. This gain
    cannot exceed $\Delta$.

    \begin{lemma}\label{lem:switch}
        If $\cF\subseteq[n]^r$, $n\ge3$ and $\nu(\cF)\le s$, then
        $\varepsilon(\cF)\le 6\Delta/n$, where $\Delta=s-|\cF|/n^{r-1}$.
    \end{lemma}

    \begin{proof}
        Choose a uniform ordered perfect matching and pair consecutive
        edges, leaving the last edge aside if necessary. For each pair
        $\bx,\by$, exchange their vertices in each part independently
        with probability $1/2$, obtaining $\bx',\by'$. Put $f=\ind_{\cF}$ and
        \[
            Q=f(\bx')+f(\by')-f(\bx)-f(\by).
        \]
        Keep only the switches with $Q>0$. They can all be made at once
        since each pair keeps its vertex set. The joint law is invariant
        under reversing the switch, so the expected gain per pair is
        $\E|Q|/2$. Thus
        \[
            \lfloor n/2\rfloor\,\E|Q|/2\le\Delta.
        \]

        A uniform ordered perfect matching is obtained by ordering each
        part independently and uniformly, and grouping vertices in equal
        positions. Thus the original vertices of a pair in each part
        are uniformly distributed over ordered pairs of distinct vertices,
        independently across parts. Given $x_i$, averaging a mean-zero function at $y_i$
        multiplies its value at $x_i$ by $-1/(n-1)$. For $x_i'$ or $y_i'$
        the multiplier is the average of $1$ and $-1/(n-1)$. Thus
        \[
            \E[f_I(\by)\mid\bx]=\left(\frac{-1}{n-1}\right)^{|I|}f_I(\bx),
            \qquad
            \E[f_I(\bx')\mid\bx]=\E[f_I(\by')\mid\bx]
              =\left(\frac{n-2}{2(n-1)}\right)^{|I|}f_I(\bx).
        \]
        The new pair has the same law as the old one. Expanding gives
        \[
            \begin{aligned}
                \tfrac14\E Q^2
                  &=\E f(\bx)^2+\E[f(\bx)f(\by)]-2\E[f(\bx)f(\bx')]\\
                  &=\sum_I\left(1+\left(\frac{-1}{n-1}\right)^{|I|}
                    -2\left(\frac{n-2}{2(n-1)}\right)^{|I|}\right)\E f_I^2,
            \end{aligned}
        \]
        where the last equality follows by orthogonality.
        For $|I|=0,1$ the coefficient vanishes. For $|I|=2$ it equals
        $n^2/(2(n-1)^2)\ge1/2$, and for $|I|\ge3$ it is at least
        $1-1/8-1/4>1/2$. Since $|Q|\le2$ and $\lfloor n/2\rfloor\ge n/3$,
        we obtain $\varepsilon(\cF)\le\E Q^2/2\le\E|Q|\le 6\Delta/n$.
    \end{proof}

    \subsection{From link densities to stars}

    We first give one estimate for integer-valued functions. We will
    use it here for the error in rounding and in \cref{sec:extension}
    for the indicator of a family of density $O(1/m)$.

    \begin{lemma}\label{lem:moment}
        Let $h$ be integer-valued on $\cP$ and suppose
        $|h_{\{i\}}|\le b$ for all $i$. Then
        \[
            V(h)\le(\E h^2)(b^2+3\E h^2)^{1/3}.
        \]
    \end{lemma}

    \begin{proof}
        Put $U=\sum_i h_{\{i\}}$. By orthogonality,
        $V(h)=\E(hU)=\E U^2\le\E h^2$. The summands are independent
        and have mean zero, so
        \[
            \E U^4=\sum_i\E h_{\{i\}}^4
               +6\sum_{i<j}\E h_{\{i\}}^2\,\E h_{\{j\}}^2
               \le b^2V(h)+3V(h)^2.
        \]
        Since $|h|^{4/3}\le h^2$, H\"older's inequality gives
        \[
            V(h)^4\le(\E h^2)^3\E U^4
            \le(\E h^2)^3(b^2+3\E h^2)V(h).
        \]
        This proves the bound, including the case $V(h)=0$.
    \end{proof}

    When $\alpha=o(1)$, we take all vertices of link density at
    least $7/8$ as centers. Applying this rule to the complement in
    \cref{sec:approx} detects vertices of link density at most $1/8$.

    \begin{lemma}\label{lem:round}
        Let $\cG\subseteq[n]^r$ have density $\alpha=o(1)$ as
        $n\to\infty$ and let $U=\{v:p_{\cG}(v)\ge7/8\}$. Then
        \[
            \bigl|\,|U|-n\alpha\bigr|+\frac{|\cG-U|}{n^{r-1}}
            +\sum_{v\in U}(1-p_{\cG}(v))
            =O(n\varepsilon(\cG)).
        \]
    \end{lemma}

    \begin{proof}
        For a uniform edge $\bx$, let $K=|\bx\cap U|$ count the centers
        on $\bx$ and put $h=\ind_{\cG}-K$. By \eqref{eq:projection},
        $\E K=|U|/n\le V(\cG)/(7/8-\alpha)^2=o(1)$ for large $n$.
        Independence gives $\E K^2\le\E K+(\E K)^2=o(1)$, so $\E h^2=o(1)$.

        The difference $p_{\cG}(x_i)-\ind_{\{x_i\in U\}}$ lies in
        $[-1/8,7/8]$. Subtracting its mean $\alpha-|U\cap X_i|/n=o(1)$
        gives $h_{\{i\}}$. Thus $|h_{\{i\}}|\le7/8+o(1)$, and
        \cref{lem:moment} gives
        $V(h)\le((7/8)^{2/3}+o(1))\E h^2$.
        Since $h$ is integer-valued, $|\E h|\le\E h^2$, so
        $(\E h)^2\le o(1)\E h^2$. Subtracting $K$ leaves all terms
        involving at least two coordinates unchanged. Thus
        \[
            \E h^2=(\E h)^2+V(h)+\varepsilon(\cG)
               \le\big((7/8)^{2/3}+o(1)\big)\E h^2+\varepsilon(\cG),
        \]
        whence $\E h^2=O(\varepsilon(\cG))$. Now $\E h=\alpha-|U|/n$,
        $h^2=1$ on $\cG-U$ and $h^2=K^2\ge K$ off $\cG$. The last
        inequality counts each missing edge once for each center on it,
        giving $\sum_{v\in U}(1-p_{\cG}(v))\le n\E h^2$ as required.
    \end{proof}

    The same proof works with $7/8$ replaced by any fixed number
    in $(0,1)$. The implied constant then depends on this choice.

    \begin{proof}[Proof of \cref{lem:blocker}\textup{(ii)}]
        The complement of $\cR$ has matching number at most $m-1$.
        Applying \cref{lem:switch} to this complement gives
        \[
            m\varepsilon(\cR)\le6\left(m-1-\frac{m^r-|\cR|}{m^{r-1}}\right)
            =6\left(\frac{|\cR|}{m^{r-1}}-1\right)=o(1).
        \]
        Since $|\cR|/m^r=(1+o(1))/m$, \cref{lem:round} gives
        $1+o(1)$ centers, hence exactly one. The same lemma bounds
        the number of edges of its star outside $\cR$ by
        $O(m^r\varepsilon(\cR))=O(|\cR|-m^{r-1})$.
    \end{proof}

    If we require all centers to lie in one part, the following
    estimate makes the dependence on the density explicit. For
    related results on approximation of $\{0,1\}$-valued functions,
    see Rubinstein and Safra~\cite{RS}.

    \begin{lemma}\label{lem:middle}
        Let $\cG\subseteq[n]^r$ have density $0<\alpha<1$. For some
        $i\in[r]$, the set $H=\{v\in X_i:p_{\cG}(v)\ge\nobreak1/2\}$ satisfies
        \[
            \frac{|\cG\triangle\{\bx\in[n]^r:x_i\in H\}|}{n^r}
            \le \frac{9\varepsilon(\cG)}{\alpha(1-\alpha)}.
        \]
    \end{lemma}

    \begin{proof}
        Put $f=\ind_{\cG}$ and $V_i=\E f_{\{i\}}^2$.
        Split the coordinates into $I$ and its complement
        $J$. Put $a=\E[f\mid\bx_I]-\alpha$, $b=\E[f\mid\bx_J]-\alpha$
        and $g=\alpha+a+b$, where $\bx_I$ is the restriction of $\bx$ to
        $I$. The terms omitted from $g$ involve coordinates on both sides,
        so $\E(g-f)^2\le\varepsilon(\cG)$. Since $-1\le g\le2$ and $f^2=f$,
        $|g(g-1)|=|(g-f)(g+f-1)|\le2|g-f|$.
        In $g(g-1)$ the term $2ab$ is orthogonal to all other terms,
        since $a,b$ are independent and $\E a=\E b=0$. Hence
        \[
            \left(\sum_{i\in I}V_i\right)\left(\sum_{j\in J}V_j\right)
               \le\E a^2\,\E b^2\le\tfrac14\E[g^2(g-1)^2]\le\varepsilon(\cG).
        \]
        Assign each coordinate independently to either side with equal
        probability. Each ordered pair of distinct indices lies in
        $I\times J$ with probability $1/4$. Averaging therefore gives
        $\sum_{i\ne j}V_iV_j\le4\varepsilon(\cG)$.
        Choose $i$ maximizing $V_i$. Since $\sum_j V_j^2\le V_iV(\cG)$,
        \[
            V(\cG)(V(\cG)-V_i)
            \le \sum_{j\ne k}V_jV_k\le4\varepsilon(\cG).
        \]
        By \eqref{eq:projection}, $V(\cG)+\varepsilon(\cG)=\alpha(1-\alpha)\le1/4$.
        Thus
        \begin{align*}
            \alpha(1-\alpha)(\alpha(1-\alpha)-V_i)
            &=V(\cG)(V(\cG)-V_i)\\
            &\quad+\varepsilon(\cG)\big(\alpha(1-\alpha)+V(\cG)-V_i\big)\\
            &\le \tfrac92\varepsilon(\cG).
        \end{align*}
        Taking the entire star at $x_i$ when $p_{\cG}(x_i)\ge1/2$
        and none of it otherwise gives an error fraction of
        \[
            \E\min\{p_{\cG}(x_i),1-p_{\cG}(x_i)\}
            \le 2\E[p_{\cG}(x_i)(1-p_{\cG}(x_i))]
            =2(\alpha(1-\alpha)-V_i).
        \]
        Combining the two bounds proves the lemma.
    \end{proof}

    \section{Matchings in nearly complete partite hypergraphs}\label{sec:extension}

    Once we have chosen $O(1)$ disjoint edges, we will delete their vertices
    and find disjoint edges through the remaining centers. The following
    lemma will do this even when the parts left by the deletions have
    different sizes.

    Throughout this section let $\cP=Y_1\times\cdots\times Y_r$ and
    $m=\min_i|Y_i|$. Assume $m\to\infty$ and $\max_i|Y_i|=O(m)$.
    The number $r$ of parts may grow arbitrarily with $m$. A missing
    edge of $\cG\subseteq\cP$ is an element of $\cP\diff\cG$. The
    missing density is $|\cP\diff\cG|/|\cP|$. A completion of $v\in Y_i$
    is a choice of one vertex from every other part. The fraction of
    completions giving missing edges is the missing link density
    $1-p_{\cG}(v)$. After deleting vertices we compute all densities
    in the product of the remaining parts.

    \begin{lemma}\label{lem:dense}
        Suppose $\cG\subseteq\cP$ has density $1-O(1/m)$ and
        $\min_v p_{\cG}(v)\ge c$ for some fixed $c>0$ independent of
        $m$ and $r$. Then for all sufficiently large $m$ there is a
        matching of size $m$ in $\cG$.
    \end{lemma}

    \begin{proof}[Proof of \cref{lem:blocker}\textup{(i)} assuming \cref{lem:dense}]
        The complement of $\cR$ in $[m]^r$ has density $1-O(1/m)$ and no
        perfect matching. If its minimum link density did not tend
        to zero, it would be at least some fixed $c>0$ along a
        subsequence, contradicting \cref{lem:dense}. A vertex of
        minimum degree in the complement gives the required star.
    \end{proof}

    By \cref{lem:blocks}, if no matching covers a smallest part, then
    $\liminf_{m\to\infty}\max_v(1-p_{\cG}(v))>0$. We use \cref{lem:choose}
    to cover the vertices where $1-p_{\cG}(v)$ exceeds a fixed threshold
    chosen in the proof of \cref{lem:dense}. Deleting these edges
    changes every remaining link density by $o(1)$.

    \subsection{Perfect matchings in random blocks}

    In each $Y_i$ choose a uniform $k_i$-subset independently,
    where $1\le k_i\le |Y_i|$. Let $Z$ be the average of a real
    function $f$ over their product. We need the formula below for
    both indicators and functions of the form $f-A_i f$.
    \begin{equation}\label{eq:restrict}
        \E Z=\E f,\qquad
        \Var Z=\sum_{I\ne\varnothing}\E f_I^2
              \prod_{i\in I}\frac{|Y_i|-k_i}{k_i(|Y_i|-1)}.
    \end{equation}
    Indeed, given the subsets, draw two independent uniform edges
    $\bx,\by$ from their product. Each is marginally uniform in $\cP$,
    and $\E Z^2=\E[f(\bx)f(\by)]$. Given $x_i$, the vertex $y_i$ equals
    $x_i$ with probability $1/k_i$ and is otherwise uniform on the
    other vertices. Thus averaging a mean-zero function at $y_i$
    multiplies its value at $x_i$ by
    \[
        \frac{1}{k_i}-\frac{1-1/k_i}{|Y_i|-1}
           =\frac{|Y_i|-k_i}{k_i(|Y_i|-1)}.
    \]
    Applying this to $f_I$ in each coordinate of $I$ and using
    orthogonality gives \eqref{eq:restrict}.

    \begin{lemma}\label{lem:blocks}
        Suppose the missing family $\cR=\cP\diff\cG$ has density
        $\alpha=O(1/m)$. If $\cG$ has no matching of size $m$, then
        \[
            1\le mV(\cR)+o(1)\le
            m\alpha\big(\max_v p_{\cR}(v)^2+3\alpha\big)^{1/3}+o(1).
        \]
    \end{lemma}

    \begin{proof}
        Partition $[m]$ into blocks of $\lfloor\sqrt m\rfloor$ consecutive
        positions, adding any remainder to the last block. The block
        sizes $t_j$ satisfy $\sqrt m/2\le t_j\le2\sqrt m$.
        Independently order each part uniformly and take the same blocks
        of positions in each part, ignoring positions beyond $m$.
        Let $Z_j$ be the missing density on the product of the $j$-th blocks.
        For any fixed ordering, if $t_j Z_j<1$, then a uniform perfect
        matching there contains fewer than one missing edge in expectation.
        Thus that block has a perfect matching in $\cG$.

        If every block had such a matching, their union would have size $m$.
        Hence some $t_j Z_j\ge1$ for every ordering. For a fixed block
        take $f=\ind_{\cR}$ and $k_i=t_j$ for all $i$ in \eqref{eq:restrict}.
        Each factor in the product is at most $1/t_j$, so
        $\E Z_j^2\le\alpha^2+V(\cR)/t_j+\alpha/t_j^2$.
        It follows that
        \[
            1\le\sum_j t_j^2\E Z_j^2
              \le m\big(2\sqrt m\,\alpha^2+V(\cR)+2\alpha/\sqrt m\big)
              =mV(\cR)+o(1).
        \]
        Apply \cref{lem:moment} to $\ind_{\cR}$, whose second moment
        is $\alpha$, using $|p_{\cR}(v)-\alpha|\le\max_w p_{\cR}(w)$.
    \end{proof}

    \subsection{Link densities after deleting an edge}

    Deleting an edge means removing all its vertices. For a surviving
    vertex in $Y_i$, the fraction of possible completions that remain is
    $\prod_{j\ne i}(1-1/|Y_j|)$, which can tend to zero. We need an
    edge whose deletion changes every surviving link density by $o(1)$.
    Here we prescribe one vertex of the edge. In \cref{sec:approx}
    we require the edge to belong to a given family.

    \begin{lemma}\label{lem:choose}
        Let $\cR\subseteq\cP$ have density $\alpha=O(1/m)$. In each case
        below we can choose an edge $\bx$ such that, after deleting
        its vertices, the maximum absolute change in link density
        over all surviving vertices is $o(1)$ for $\cR$.
        \begin{enumerate}
            \item If $1-p_{\cR}(v)\ge c$ for a fixed $c>0$, we can
            take $\bx\notin\cR$ through $v$ and keep the new density of
            $\cR$ at most $\alpha+o(1/m)$.
            \item If $\cA\subseteq\cP$ has density $\Theta(1/m)$ and
            $\max_v p_{\cA}(v)=o(1)$, we can take $\bx\in\cA$ and keep
            the new density of $\cR$ at $O(1/m)$. The density of $\cA$
            changes by $o(1/m)$ and each surviving link density of
            $\cA$ changes by $o(1)$.
        \end{enumerate}
    \end{lemma}

    \begin{proof}
        Fix any set of parts and independently delete one uniform vertex
        in each of them. Let $Z$ be the new density of
        $\cR$. Each factor in \eqref{eq:restrict} is zero for an
        untouched part and $(|Y_i|-1)^{-2}$ for a part with a deletion.
        Hence
        \begin{equation}\label{eq:one}
            \E(Z-\alpha)^2\le
            \frac{V(\cR)}{(m-1)^2}+\frac{\alpha}{(m-1)^4}=O(m^{-3}).
        \end{equation}

        To control all links at once, for $v\in Y_i$ let $p'(v)$
        be its link density in $\cR$ after the deletions
        in the other parts. This is defined even for a deleted vertex.
        Put $\bar p_i'=|Y_i|^{-1}\sum_{v\in Y_i}p'(v)$. Since $Z$ is
        the average of the same values over the surviving vertices of
        $Y_i$, we have $|\bar p_i'-Z|\le1/|Y_i|$.

        To remove the change in density common to a whole part, fix
        $x_i=v$ in $f-A_i f$, where $f=\ind_{\cR}$. Its average over
        the other parts is $p_{\cR}(v)-\alpha$ before the deletions and
        $p'(v)-\bar p_i'$ afterwards. Since $f-A_i f=\sum_{I\ni i}f_I$,
        the nonconstant terms on the other parts are precisely the
        restrictions of $f_I$ with $i\in I$ and $|I|\ge2$. Each still
        has mean zero in every coordinate of $I\diff\{i\}$.
        Apply \eqref{eq:restrict} on those other parts and sum over
        $v$ and $i$. Each term has $|I|-1$ factors at most $(m-1)^{-2}$,
        and summing its mean square over $v\in Y_i$ gives
        $|Y_i|\E f_I^2$. Thus
        \[
            \E\sum_i\sum_{v\in Y_i}
              \big(p'(v)-\bar p_i'-p_{\cR}(v)+\alpha\big)^2
            \le\sum_{|I|\ge2}\E f_I^2
                  \frac{\sum_{i\in I}|Y_i|}{(m-1)^{2(|I|-1)}}
            =O(\alpha/m).
        \]
        Indeed, $|I|/(m-1)^{2(|I|-1)}$ is largest at $|I|=2$ for $m\ge3$.
        Thus the fraction is at most $2\max_i|Y_i|/(m-1)^2=O(1/m)$,
        and $\varepsilon(\cR)\le\alpha$.
        For each $i,v$ we have
        \[
            |p'(v)-p_{\cR}(v)|\le
            |p'(v)-\bar p_i'-p_{\cR}(v)+\alpha|+1/m+|Z-\alpha|.
        \]
        Only the first term depends on the vertex. Bound its squared
        maximum by the sum above and use \eqref{eq:one} to get
        \begin{equation}\label{eq:links}
            \E\max_{i,v}|p'(v)-p_{\cR}(v)|^2=O(m^{-2}).
        \end{equation}

        In \textup{(i)} first delete $v$ from its part. This changes each
        surviving link density by at most $1/m$ and increases the density
        of $\cR$ by at most $\alpha/(m-1)=O(m^{-2})$.
        Delete a uniform vertex from every other part, conditioning on
        the chosen vertices completing $v$ to an edge outside the original
        $\cR$. This event has probability $1-p_{\cR}(v)$. Thus conditioning
        increases the bounds in \eqref{eq:one} and \eqref{eq:links},
        applied after the first deletion, by a factor of at most
        $1/(1-p_{\cR}(v))\le1/c$. The expected sum of the squared link error
        in \eqref{eq:links} and $m^2$ times the squared density error is
        $o(1)$, so some choice has both required properties.

        In \textup{(ii)} delete a uniform edge, conditioning on
        $\bx\in\cA$. The probability of this event is $\Theta(1/m)$.
        For $h=\ind_{\cA}$ we have $|h_{\{i\}}|\le\max_v p_{\cA}(v)=o(1)$
        and $\E h^2=\Theta(1/m)$. Thus \cref{lem:moment} gives $V(\cA)=o(1/m)$,
        so the bound in \eqref{eq:one} for $\cA$ is $o(m^{-3})$ before
        conditioning. After conditioning, the
        expected squared density errors for $\cR$ and $\cA$ are therefore
        $O(m^{-2})$ and $o(m^{-2})$, respectively. Both expected squared
        maximum link errors are $O(1/m)$ by \eqref{eq:links}. By Markov's
        inequality some choice keeps all four squared errors at most five
        times their respective conditional means.
    \end{proof}

    \begin{proof}[Proof of \cref{lem:dense}]
        Write $\cR=\cP\diff\cG$ and let $\alpha\le C/m$ be its density.
        Choose $b>0$ so small that $(C+1)(4b^2)^{1/3}<1$.
        By \eqref{eq:projection}, the number of vertices with
        $p_{\cR}(v)>b$ is at most
        \[
            \frac{(\max_i|Y_i|)V(\cR)}{(b-\alpha)^2}=O(1)
        \]
        for large $m$. Cover these vertices successively by disjoint edges
        of $\cG$, skipping vertices already covered. At each step use
        \cref{lem:choose}\textup{(i)} and delete the chosen edge.
        Over $O(1)$ steps each surviving link density changes by $o(1)$.
        Thus every vertex we prescribe still has link density at least
        $c-o(1)\ge c/2$ in $\cG$, and the missing density is at most
        $(C+o(1))/m$.

        After $\ell$ steps the smallest part has size $m-\ell$, and all
        remaining missing link densities are at most $b+o(1)\le2b$.
        If no matching of size $m-\ell$ exists, \cref{lem:blocks} gives
        $1\le C(4b^2)^{1/3}+o(1)$, a contradiction.
        Adding back the $\ell$ chosen edges completes the matching.
    \end{proof}

    \section{Construction of an approximate cover}\label{sec:approx}

    We now prove \cref{lem:approx}. Let $\cF$ satisfy its hypotheses.
    In particular, when $s=n-1$ any two vertices in different parts can
    be covered together by some matching of $\cF$. Recall that
    $0\le\Delta=s-|\cF|/n^{r-1}<(1-1/n)^{r-1}$. Pass to a subsequence with
    \[
        s/n\to p,\qquad (1-1/n)^{r-1}\to\lambda,\qquad p,\lambda\in[0,1].
    \]
    The density of $\cF$ is $(s-\Delta)/n$ and hence tends to $p$.

    Our first aim is to find a set $H$ of $s+O(1)$ vertices and reserve one
    edge of $\cF$ for each of them. We express this requirement by
    allowing all edges avoiding $H$, and allowing an edge meeting $H$
    only if it belongs to $\cF$ and contains just one vertex of $H$.
    Thus put
    \[
        \cJ_H=\{\be\in\Omega:\be\cap H=\varnothing\}
           \ \cup\ \{\be\in\cF:|\be\cap H|=1\}.
    \]
    From a matching in $\cJ_H$ covering $H$, retain only the edges
    meeting $H$. These are $|H|$ disjoint edges of $\cF$. The family
    excluded from $\cJ_H$ is precisely
    the family used in \eqref{eq:budget}, with $H$ in place of $S$.
    In particular,
    \begin{equation}\label{eq:aux}
        |\Omega\diff\cJ_H|\le |H|n^{r-1}-|\cF|+|\cF-H|.
    \end{equation}

    \subsection{Choosing centers by degree}

    By \cref{lem:switch}, $\varepsilon(\cF)=\varepsilon(\Omega\diff\cF)\le6\Delta/n$.
    We will choose $H$ and a set $E$ of exceptional vertices outside
    $H$ such that
    \begin{equation}\label{eq:initial}
        \bigl|\,|H|-s\bigr|+\frac{|\cF-H|}{n^{r-1}}=O(\Delta),\qquad
        \liminf_{n\to\infty}\min_{v\notin E}p_{\cJ_H}(v)>0.
    \end{equation}
    The second condition gives one positive lower bound for all
    vertices outside $E$ and all sufficiently large $n$ on the
    chosen subsequence. We need exceptions only for $p=1$.

    \paragraph{Choosing $H$ when $p<1$.}
    Write $\alpha=|\cF|/n^r$, so $n\alpha=s-\Delta$.
    If $p=0$, take $H=\{v:p_{\cF}(v)\ge7/8\}$. The first bound
    in \eqref{eq:initial} follows from \cref{lem:round}, since
    $n\varepsilon(\cF)\le6\Delta$. The centers may lie in several parts.

    If $0<p<1$, take $H$ from \cref{lem:middle}. Since
    $\alpha(1-\alpha)\to p(1-p)>0$, the union of the stars at $H$
    differs from $\cF$ on a fraction $O(\varepsilon(\cF))$ of the
    product. These stars are disjoint, so their union has density
    $|H|/n$. Multiplying the error fraction by $n$ bounds both
    $\bigl|\,|H|-n\alpha\bigr|$ and $|\cF-H|/n^{r-1}$, proving the
    first bound in \eqref{eq:initial}.

    Every vertex outside $H$ has link density
    at least $1-|H|/n$ in $\cJ_H$, by counting completions avoiding $H$.
    At a vertex of $H$ the link density is at least $7/8-|H|/n$ when
    $p=0$, and at least $1/2$ when $0<p<1$ since then $H$ lies in
    one part. Take $E=\varnothing$. Since $|H|/n\to p<1$, these bounds give the
    second assertion of \eqref{eq:initial}.

    \paragraph{Choosing $H$ when $p=1$.}
    The complement has density $(n-s+\Delta)/n=o(1)$.
    We seek a part in which at least $n-s$ vertices can be left out of
    $H$. Put $B=\{v:p_{\cF}(v)\le1/8\}$. By \cref{lem:round} applied
    to the complement,
    \begin{equation}\label{eq:low}
        \bigl|\,|B|-(n-s)\bigr|+\frac{|(\Omega\diff\cF)-B|}{n^{r-1}}
             +\sum_{v\in B}p_{\cF}(v)=O(\Delta).
    \end{equation}
    Deleting $B$ removes at most a fraction $|B|/n=o(1)$ of the product
    and of the completions at any surviving vertex. Every remaining
    part has size between $n-|B|$ and $n$, hence $(1+o(1))n$.
    The remaining family has missing density $O(1/n)$ and minimum
    link density at least $1/8-o(1)$. If every part had at least
    $s+1$ vertices left,
    \cref{lem:dense} would give a matching of size at least $s+1$.
    Thus some part contains at least $n-s$ vertices of $B$.

    There is only one such part. Otherwise choose $n-s$ vertices of
    $B$ in each of two parts. Each meets at least $7n^{r-1}/8$
    missing edges. Subtracting at most $n^{r-2}$ for each of the
    $(n-s)^2$ pairs in different parts and dividing by $n^{r-1}$ gives
    \[
        n-s+\Delta\ge \tfrac74(n-s)-\frac{(n-s)^2}{n},
        \qquad (n-s)\left(\tfrac34-\frac{n-s}{n}\right)\le\Delta<1.
    \]
    Since $n-s=o(n)$, this forces $s=n-1$ and
    $(1-1/n)^{r-1}>\Delta\ge3/4-1/n$. Let $a,b$ be the two chosen
    vertices. Some matching in $\cF$ covers both. Keep only the one
    or two edges covering them and delete their vertices.
    At most $(1+\Delta-7/4+1/n)n^{r-1}\le(1/4+1/n)n^{r-1}$
    missing edges survive. In any star whose center survives, each
    deleted edge rules out $n^{r-1}-(n-1)^{r-1}$ choices for the free
    coordinates. By the union bound at least
    \[
        2(n-1)^{r-1}-n^{r-1}>(2\Delta-1)n^{r-1}
            \ge(1/2-2/n)n^{r-1}
    \]
    edges of the star remain. A uniform perfect matching therefore
    contains fewer than one missing edge in expectation. This extends
    the chosen edges to a perfect matching in $\cF$, a contradiction.

    Relabel so that $|B\cap X_1|\ge n-s$. Put $H=X_1\diff B$ and
    $E=B\diff X_1$. We have
    \begin{equation}\label{eq:exception}
        H\subseteq X_1,\quad E\cap X_1=\varnothing,\quad
        |E|=O(1),\quad |E\cap X_i|\le n-s-1\quad(i\in[r]).
    \end{equation}
    Indeed $|E|\le |B|-(n-s)$, and uniqueness gives the last bound.
    Now $0\le s-|H|\le |B|-(n-s)$, and every edge of $\cF-H$ meets
    $B\cap X_1$. Thus \eqref{eq:low} gives the first bound in
    \eqref{eq:initial}. The family $\cJ_H$ contains $\cF$ and all
    edges through $B\cap X_1$, proving the second bound.

    If $\lambda=0$, then $\Delta<(1-1/n)^{r-1}=o(1)$, so \eqref{eq:initial}
    gives $|H|=s$ by integrality and $|\cF-H|=O((n-1)^{r-1})$.
    This proves \cref{lem:approx} with $S=H$ in this case.

    \subsection{Disjoint edges through the centers}

    Suppose henceforth that $\lambda>0$. We will add $O(1)$ vertices
    to $H$. We keep $E$ fixed and maintain
    \begin{equation}\label{eq:maintain}
        |H|=s+O(1),\quad |\cF-H|=O(n^{r-1}),\quad
        \liminf_{n\to\infty}\min_{v\notin E}p_{\cJ_H}(v)>0.
    \end{equation}
    If $p=1$ we also maintain \eqref{eq:exception}.
    By \eqref{eq:aux}, the missing density of $\cJ_H$ is $O(1/n)$.

    \begin{lemma}\label{lem:through}
        Suppose \eqref{eq:maintain} holds, with $E=\varnothing$ or
        \eqref{eq:exception}. Let $M$ be a matching of $j=O(1)$ edges
        in $\cF-H$. If $E\ne\varnothing$, assume $|H|+j\le s+1$.
        Suppose that after deleting the vertices of $M$, the missing
        density of $\cJ_H$ is still $O(1/n)$ and the last inequality
        of \eqref{eq:maintain} still holds, with the minimum taken
        over surviving vertices outside $E$ and link densities computed
        in the remaining product. Then $M$ extends to $|H|+j$ disjoint
        edges of $\cF$ for all sufficiently large $n$.
    \end{lemma}

    \begin{proof}
        Delete the remaining vertices of $E$. If $E\ne\varnothing$, each
        part still has size at least $n-j-(n-s-1)=s+1-j\ge|H|$.
        Delete vertices of $X_1$ outside $H$ until $X_1$ has the minimum
        part size. The deletions after removing $M$ affect only $O(1)$
        vertices in total, so cost at most an $O(1/n)$ fraction of the
        remaining product and of the completions of any surviving vertex. Thus
        \cref{lem:dense} gives a matching in $\cJ_H$ covering every
        smallest part. This covers $H$, since all parts have equal size
        if $E=\varnothing$, and otherwise $H\subseteq X_1$.
        Add just the $|H|$ edges through $H$ to $M$.
    \end{proof}

    \subsection{Edges avoiding the centers}

    We enlarge $H$ until $\max_v p_{\cF-H}(v)=o(1)$. This is the
    link density condition needed in \cref{lem:choose}\textup{(ii)}
    to choose disjoint edges of $\cF-H$.

    Initially $|H|\le s$. Indeed this holds by construction for $p=1$,
    and otherwise follows by applying \cref{lem:through} to the empty
    matching. Pass to a subsequence on which $s-|H|$ is constant.

    If $\max_v p_{\cF-H}(v)$ does not tend to zero, pass to a
    subsequence and choose a maximizing vertex $v$ at each $n$ so
    that $\liminf_{n\to\infty}p_{\cF-H}(v)>0$. In particular $v\notin H$.
    Put $H'=H\cup\{v\}$. Then $p_{\cJ_{H'}}(v)=p_{\cF-H}(v)$.
    Other link densities fall by at most $1/n$, since only edges
    through $v$ can be lost. For $p=1$ we have $v\in X_1$, since
    $p_{\cF-H}(w)\le(n-|H|)/n=o(1)$ for $w\notin X_1$. Thus $H'$
    preserves our conditions. By \cref{lem:through} with the empty
    matching we cannot reach $s+1$ centers. Each addition reduces
    the nonnegative integer $s-|H|$ by one. Thus after $O(1)$
    additions we have $|H|\le s$ and $\max_v p_{\cF-H}(v)=o(1)$.

    We claim that $|\cF-H|=o(n^{r-1})$. Otherwise \eqref{eq:maintain}
    gives a subsequence on which $\cF-H$ has density $\Theta(1/n)$.
    By \eqref{eq:aux}, $\Omega\diff\cJ_H$ has density $O(1/n)$. Apply
    \cref{lem:choose}\textup{(ii)} with $\cA=\cF-H$ and $\cR=\Omega\diff\cJ_H$,
    deleting the vertices of each chosen edge. In $s+1-|H|=O(1)$ steps the densities
    remain $\Theta(1/n)$ and $O(1/n)$, respectively, and all surviving
    link densities change by $o(1)$. Thus the $s+1-|H|$ chosen edges
    of $\cF-H$ extend by \cref{lem:through} to $s+1$ disjoint edges
    of $\cF$, a contradiction.

    Since $s-(1-1/n)^{r-1}<|\cF|/n^{r-1}\le |H|+o(1)$,
    we have $|H|\ge s-1$. If $\lambda=1$, then $r=o(n)$.
    In this case every matching of at most two edges in $\cF-H$
    satisfies the density conditions of \cref{lem:through}. Indeed,
    deleting its vertices costs at most a fraction $2r/n=o(1)$ of
    the product and of the completions of any surviving vertex. Thus the missing
    density is at most $O(1/n)/(1-2r/n)=O(1/n)$, and each surviving
    link density decreases by at most $2r/n$. If $|H|=s$, even
    one edge of $\cF-H$ would extend to $s+1$ edges, and such an edge
    exists since $\tau(\cF)>s$. Thus $|H|=s-1$, and two disjoint
    edges of $\cF-H$ would likewise extend to $s+1$ edges. Hence
    $\cF-H$ is intersecting, giving \cref{lem:approx}\textup{(i)}.

    For $0<\lambda<1$ the last size bound forces $|H|=s$. Taking
    $S=H$ gives $|\cF-S|=o(n^{r-1})$ and hence
    $|\cF-S|=o((n-1)^{r-1})$, since $(1-1/n)^{r-1}\to\lambda>0$.
    This proves \cref{lem:approx}
    and completes the proof of \cref{prop:structure}.\hfill$\square$

    \section{Remark}

    For parts of sizes $n_1\le\cdots\le n_r$, Frankl and
    Nie~\cite[Theorem~1.8]{FN} obtained the maximum $n_1+n_2+n_3-2$
    when $r=3$, $s=1$ and $n_1\ge2$. For each fixed $r\ge3$ and
    $s\ge1$, their result~\cite[Theorem~3.4]{FN} gives a constant
    $\delta=\delta(r,s)>0$ for which they determine the maximum when
    $n_1$ is sufficiently large and $n_r\le(1+\delta)n_1$.

    For sufficiently large $n_1$, our method places no upper bound on $n_r/n_1$.
    We switch pairs of edges in a uniformly random matching of
    size $n_1$ in the complete product. A center in the $i$-th part
    has weight $n_1/n_i$, the probability that the matching covers it.
    Without a bound on $n_r/n_1$, the extension argument in
    \cref{sec:extension} requires more involved estimates.
    We omit the proof of \cref{prop:unequal}.

    \begin{proposition}\label{prop:unequal}
        There is an absolute constant $n_0$ such that the following
        holds for all integers $r\ge3$, $n_0\le n_1\le\cdots\le n_r$
        and $1\le s<n_1$. Among all families
        $\cF\subseteq[n_1]\times\cdots\times[n_r]$ with
        $\nu(\cF)\le s<\tau(\cF)$, the maximum of $|\cF|$ is
        \[
            s\prod_{i=2}^r n_i
            -\min_{3\le k\le r}
            \left\{\left(\prod_{i=2}^k(n_i-1)-(n_1-s)\right)
            \prod_{i=k+1}^r n_i\right\},
        \]
        with one exception. If $s=n_1-1$ and $n_2=n_1$, replace
        $n_1-s$ by $n_1-1$ in the formula. An empty product equals one.
    \end{proposition}

    For each $k$, use the construction of $\cE_s$ in \cref{sec:examples}
    on the first $k$ parts. In the exceptional case use $\cD_1$ instead,
    since every matching of size $n_1$ must cover all vertices in
    the first two parts. In both constructions the last $r-k$ coordinates
    are unrestricted, giving the factor $\prod_{i=k+1}^r n_i$.
    When all parts have the same size, $k=r$ attains the minimum
    and we recover \cref{thm:main}.

    \section*{Declaration of AI use.} The authors acknowledge the use of ChatGPT-6.3 Astra during the exploratory stage of this project. All mathematical arguments and proofs presented in the final manuscript were developed and rigorously verified by the authors. The authors take full responsibility for the content of the manuscript.

\end{document}